\documentclass[12pt,a4paper]{elsarticle}

\usepackage[T1]{fontenc}
\usepackage{lmodern}
\usepackage{amsmath,amssymb,amsthm,mathtools}
\usepackage{comment}
\usepackage{enumitem}
\usepackage{needspace}
\usepackage{subcaption}
\usepackage[hidelinks]{hyperref}
\usepackage{microtype}
\usepackage{tikz}
\newtheorem{theorem}{Theorem}[section]
\newtheorem{lemma}[theorem]{Lemma}
\newtheorem{proposition}[theorem]{Proposition}
\newtheorem{corollary}[theorem]{Corollary}
\newtheorem{problem}[theorem]{Problem}
\theoremstyle{definition}
\newtheorem{definition}[theorem]{Definition}
\theoremstyle{remark}

\newcommand{\Qminus}{Q_3^{-}}
\newcommand{\Ktwothree}{K_{2,3}}
\newcommand{\med}{\operatorname{med}}

\begin{document}

\begin{frontmatter}

\title{Modularity and hypercube characterizations for \(k\)-median graphs}
\tnotetext[t1]{This work was partially supported by the National Natural Science Foundation of China (No. 12071410).}

\author{Meilin Yan}
\author{Yan-Ting Xie}
\author{Zhaoman Huang}
\author[1]{Shou-Jun Xu\corref{mycorrespondingauthor}}
\cortext[mycorrespondingauthor]{Corresponding author}
\ead{shjxu@lzu.edu.cn}
\address[1]{School of Mathematics and Statistics, Gansu Center for Applied Mathematics, Lanzhou University, Lanzhou, Gansu 730000, China}

\begin{abstract}
For some positive integer \(k\), Hellmuth and Thekkumpadan Puthiyaveedu (2025) introduced \(k\)-median graphs. A graph \(G\) with vertex set $V(G)$ is called \(k\)-median graph if there exist at least \(k\) distinct vertices \(\mu_1,\ldots,\mu_k\in V(G)\) such that, for all \(u,v\in V(G)\) and all \(1\leq i\leq k\), there is a unique vertex lying on a shortest path between each pair of vertices among \(\mu_i,u,v\). In particular \(k=|V(G)|\), \(G\) is exactly a median graph, which are the most well known and studied class of isometric subgraphs of hypercubes. If we  relax the uniqueness condition in the definition of median graphs, then we get modular graphs, i.e., a graph $G$ is called \emph{modular} if every triple of its vertices has at least one common vertex on shortest paths between every pair of the triple.

In this paper, first we prove that, for any positive integer $k$, every \(Q_3^{-}\)-free \(k\)-median graph is modular, where \(Q_3^{-}\) is the graph obtained from \(Q_3\) by deleting a vertex. Combined with known results, we give a positive answer to a problem in the paper mentioned above: every non-median \(k\)-median graph contains an induced \(Q_3^{-}\) or an induced \(K_{2,3}\). Furthermore, we show that, for any $k$, every finite \(r\)-regular \(K_{2,3}\)-free \(k\)-median graph is isomorphic to the hypercube \(Q_r\), which extends Mulder's classical theorem that every finite regular median graph is a hypercube [J. Graph Theory, 1980]. 
\end{abstract}

\end{frontmatter}
\section{Introduction}
\label{sec:intro}

Median graphs form a natural common generalization of trees and hypercubes. The \(n\)-dimensional hypercube \(Q_n\) has as its vertices the binary strings of length \(n\), with two vertices adjacent if and only if their Hamming distance is one. Although trees and hypercubes seem quite different, they share a remarkable property: for any three vertices \(u,v,w\), there is a unique vertex that lies simultaneously on a shortest path between every pair of them \cite{KlavzarMulder1999,Nebesky1971}. Graphs with this property are called \emph{median graphs}. Their theory has its origins in early studies of median structures and related graph classes \cite{Avann1961,MulderSchrijver1979,Nebesky1971}. Let $G$ be a graph with vertex set $V(G)$, \(I(u,v)\) the set of all vertices lying on shortest \(u,v\)-paths for vertices \(u,v\in V(G)\). Set \(I(x,y,z):=I(x,y)\cap I(x,z)\cap I(y,z)\). A vertex in \(I(x,y,z)\) is called a \emph{median} of the triple \(\{x,y,z\}\). When it is unique, we denote it by \(\med(x,y,z)\). Thus, a graph \(G\) is \emph{median} if  \(|I(x,y,z)|=1\) for all \(x,y,z\in V(G)\). Every median graph is an isometric subgraph of hypercubes (called partial cube) \cite{Bandelt1984}.

 A vertex $\mu\in V(G)$ is called a \emph{medico vertex} if $|I(\mu,u,v)|=1$ for all $u,v\in V(G)$. Medico vertices also arise in the study of rooted median graphs. In particular, Bruckmann, Stadler, and Hellmuth \cite{BSH2022} used rooted median graphs to represent edge-colored graphs, where the median associated with a fixed root encodes the color of a pair of vertices. An alternative definition of median graphs $G$ is that every vertex in $G$ is a medico vertex. A natural way to generalize median graphs is a graph in which there exist $k$ medico vertices for $1\leq k\leq |V(G)|$, called $k$-median graph, introduced by Hellmuth and Thekkumpadan Puthiyaveedu \cite{HP2025}. 
 They further established several structural properties of $k$-median graphs, including bipartiteness and $\mu$-meshedness with respect to every medico vertex $\mu$, as well as characterizations involving convexity and interval conditions.

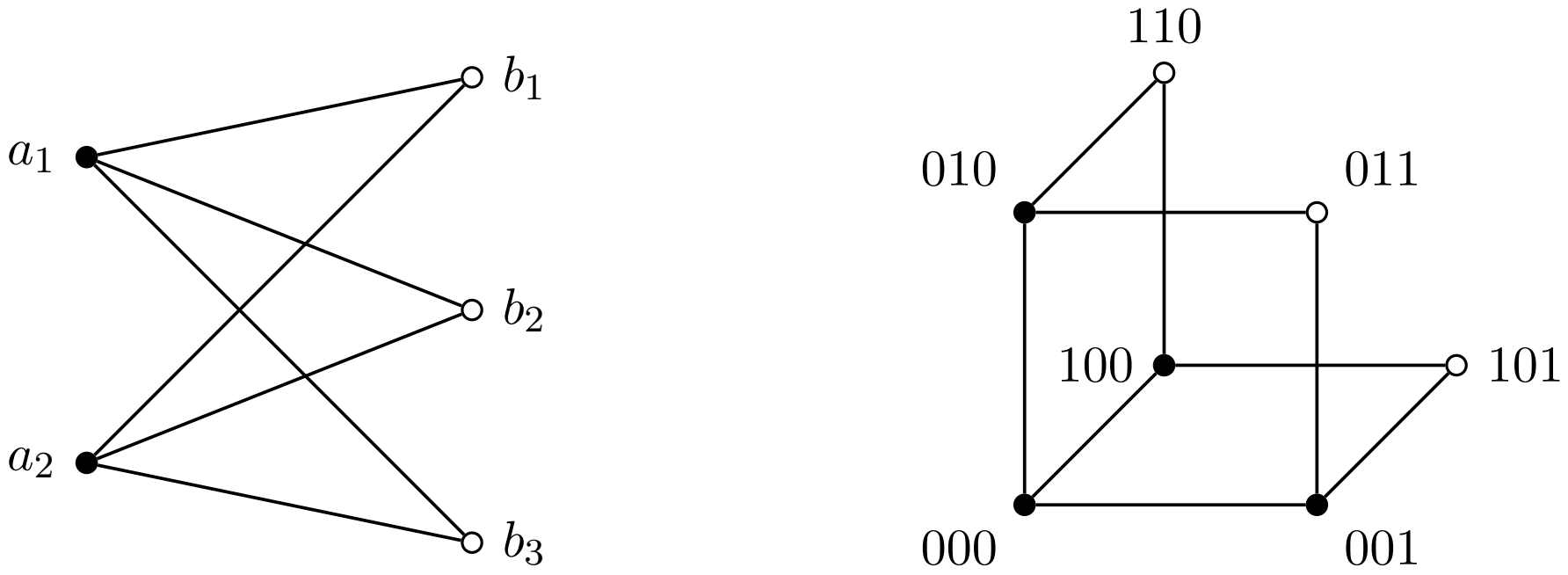
\begin{figure}[htbp]
\centering

\begin{subfigure}[t]{0.42\textwidth}
\centering
\begin{tikzpicture}[
  x=1cm,y=1cm,
  every node/.style={font=\small},
  edge/.style={draw=black,line width=0.7pt},
  vertex/.style={
    circle,
    draw=black,
    fill=white,
    line width=0.6pt,
    inner sep=0pt,
    minimum size=4.2pt
  },
  medico/.style={
    circle,
    draw=black,
    fill=black,
    line width=0.6pt,
    inner sep=0pt,
    minimum size=4.2pt
  }
]

\node[medico,label=left:{$a_1$}] (a1) at (0,1.15) {};
\node[medico,label=left:{$a_2$}] (a2) at (0,-1.15) {};

\node[vertex,label=right:{$b_1$}] (b1) at (2.9,1.75) {};
\node[vertex,label=right:{$b_2$}] (b2) at (2.9,0) {};
\node[vertex,label=right:{$b_3$}] (b3) at (2.9,-1.75) {};

\foreach \u in {a1,a2}{
  \foreach \v in {b1,b2,b3}{
    \draw[edge] (\u)--(\v);
  }
}

\end{tikzpicture}
\caption{$K_{2,3}$}
\label{fig:K23-medico}
\end{subfigure}
\hfill
\begin{subfigure}[t]{0.52\textwidth}
\centering
\begin{tikzpicture}[
  x=1cm,y=1cm,
  every node/.style={font=\small},
  edge/.style={draw=black,line width=0.7pt},
  vertex/.style={
    circle,
    draw=black,
    fill=white,
    line width=0.6pt,
    inner sep=0pt,
    minimum size=4.2pt
  },
  medico/.style={
    circle,
    draw=black,
    fill=black,
    line width=0.6pt,
    inner sep=0pt,
    minimum size=4.2pt
  }
]

\node[medico,label=below left:{$000$}] (000) at (0,0) {};
\node[medico,label=below right:{$001$}] (001) at (2.2,0) {};
\node[medico,label=above left:{$010$}] (010) at (0,2.2) {};
\node[vertex,label=above right:{$011$}] (011) at (2.2,2.2) {};

\node[medico,label=left:{$100$}] (100) at (1.05,1.05) {};
\node[vertex,label=right:{$101$}] (101) at (3.25,1.05) {};
\node[vertex,label=above:{$110$}] (110) at (1.05,3.25) {};

\draw[edge] (000)--(001);
\draw[edge] (001)--(011);
\draw[edge] (011)--(010);
\draw[edge] (010)--(000);

\draw[edge] (000)--(100);
\draw[edge] (001)--(101);
\draw[edge] (010)--(110);

\draw[edge] (100)--(101);
\draw[edge] (100)--(110);

\end{tikzpicture}
\caption{$Q_3^{-}=Q_3-\{111\}$}
\label{fig:Q3minus-medico}
\end{subfigure}

\caption{A modular, non-median 2-median graph (left) and a 4-median, non-modular graph (right).}
\label{fig:two-obstructions}
\end{figure}

Another natural generalization of median graphs is given by modular graphs, in which every triple of vertices has at least one median, but not necessarily a unique one. More precisely, a graph $G$ is called \emph{modular} if $I(x,y,z)\neq\emptyset$ for all $x,y,z\in V(G)$. Obviously, every median graph is modular. The structural relationships among median, modular, and weakly modular graphs, together with their metric properties, are surveyed by Bandelt and Chepoi \cite{BandeltChepoi2008}. Bandelt, van de Vel, and Verheul \cite{BandeltVanDeVelVerheul1993} studied neutral vertices in modular graphs, which correspond to medico vertices in this setting. A classical characterization states that a graph is median if and only if it is modular and $K_{2,3}$-free \cite{KlavzarMulder1999}. However, $k$-median graphs need not be modular or $K_{2,3}$-free. For example, $K_{2,3}$ is a modular $2$-median graph that is not median(See Figure \ref{fig:two-obstructions} (a)), whereas $Q_3^{-}$, obtained by deleting one vertex from $Q_3$, is a $4$-median graph that is not modular (See Figure \ref{fig:two-obstructions} (b)). These examples illustrate two distinct ways in which the median property can fail in a $k$-median graph. Hellmuth and Thekkumpadan Puthiyaveedu \cite[Corollary~5.16]{HP2025} showed that every modular $k$-median graph that is not median contains an induced $K_{2,3}$. They also proved that a $k$-median graph contains an induced $Q_3^{-}$ if and only if it contains an induced $6$-cycle \cite[Proposition~4.13]{HP2025}. They left open whether every non-median $k$-median graph must contain at least one of $K_{2,3}$ and $Q_3^{-}$ as induced subgraphs, and posed the following problem.

\begin{problem}\cite[Problem 1]{HP2025}
\label{prob:HP2025}
Does every $k$-median graph that is not a median graph
contain an induced $Q_3^{-}$ or $K_{2,3}$?
\end{problem}

We resolve this problem by establishing the following modularity result.

\begin{theorem}\label{thm:problem1}
Every $\Qminus$-free $k$-median graph is modular. Therefore, every non-median $k$-median graph contains an induced $Q_3^{-}$ or an induced $K_{2,3}$.
\end{theorem}

Now we can consider another interesting question: which regular connected subgraph of hypercubes are exactly hypercube. Several characterizations of hypercubes combine regularity with additional structural conditions. Mulder \cite{Mulder1979} studied hypercubes within the class of $(0,\lambda)$-graphs, while Bouanane and Berrachedi \cite{BouananeBerrachedi2017} considered local properties of $4$-cycles. Hedman and Pong \cite{HedmanPong2010} proved that a connected bipartite regular meshed graph is a hypercube if and only if every pair of vertices at distance two has exactly two common neighbors. Bre\v{s}ar \cite{Bresar2007} characterized almost-median graphs in terms of convex cycles. More recently, Xie, Feng, and Xu \cite{XieFengXu2024} showed that a regular partial cube is a hypercube if and only if all its convex cycles are $4$-cycles, thereby extending Mulder's theorem to regular almost-median graphs. Mulder's classical theorem \cite{Mulder1980}: regular median graphs are hypercubes. Combined with Theorem~\ref{thm:problem1}, an alternative statement for Mulder's theorem is every finite regular $k$-median graph containing neither an induced $Q_3^-$ nor an induced $K_{2,3}$ is a hypercube. A natural question is whether we can weaken the condition while preserving the conclusion. The hypercube \(Q_n\) itself is a median graph. A fundamental property of median graphs is that they are \(K_{2,3}\)-free. Thus, being \(K_{2,3}\)-free is necessary.Consequently, we arrive at the following result.

\begin{theorem}\label{thm:hypercube-main}
For every integer $1\leq k\leq |V(G)|$, if $G$ is a finite, $r$-regular, $\Ktwothree$-free $k$-median graph, then $G\cong Q_r$.
\end{theorem}

The remainder of the paper is organized as follows. Section~\ref{sec:prelim} collects the necessary definitions and preliminary results. In Section~\ref{sec:problem1}, we establish the modularity of $Q_3^{-}$-free $k$-median graphs. Section~\ref{sec:regular-structure} provides the hypercube characterization of finite regular $K_{2,3}$-free $k$-median graphs. Section~\ref{sec:conclusion} concludes the paper with two open problems.

\section{Preliminaries}\label{sec:prelim}

In this paper, all graphs are finite, simple, and undirected unless otherwise stated. Let $G$ be a graph with vertex set $V(G)$ and edge set $E(G)$. Two vertices $u,v\in V(G)$ are adjacent if $uv\in E(G)$. A path of length $n$ is a sequence $\langle u_0,u_1,\ldots,u_n\rangle$ of $n+1$ distinct vertices in which consecutive vertices are adjacent. Such a path is called a $u_{0},u_{n}$-path. A graph is \emph{connected} if every pair of vertices is joined by a path. For $u,v\in V(G)$, the distance $d_G(u,v)$ is the length of a shortest $u,v$ path, with $d_G(u,v)=\infty$ if no such path exists. A cycle of length $n\ge 3$ is a sequence $\langle u_0,u_1,\ldots,u_{n-1},u_0\rangle$ in which $u_0,\ldots,u_{n-1}$ are distinct and consecutive vertices, including $u_{n-1}$ and $u_0$, are adjacent. A $4$-cycle is also called a \emph{square}.

For $v\in V(G)$, the neighborhood of $v$ is $N_G(v):=\{u\in V(G):uv\in E(G)\}$, and its degree is $\deg_G(v):=|N_G(v)|$. A graph $G$ is \emph{$r$-regular} if $\deg_G(v)=r$ for every $v\in V(G)$. We omit the subscript $G$ from $d_G$, $N_G$, and $\deg_G$ whenever no confusion arises.

For $S\subseteq V(G)$, let $G[S]$ denote the subgraph of $G$ induced by $S$. A graph $G$ is \emph{$H$-free} if it contains no induced subgraph isomorphic to $H$. A graph $G$ is \emph{bipartite} if its vertex set admits a partition $V(G)=V_1\mathbin{\dot\cup}V_2$ such that every edge has one endpoint in $V_1$ and the other in $V_2$. A bipartite graph with vertex sets $V_1$ and $V_2$ is \emph{complete bipartite} if every vertex in $V_1$ is adjacent to every vertex in $V_2$. Such a graph is denoted by $K_{a,b}$, where $a=|V_1|$ and $b=|V_2|$.

A subgraph $H$ of $G$ is \emph{isometric} if $d_H(u,v)=d_G(u,v)$ for all $u,v\in V(H)$. A vertex set $S\subseteq V(G)$ is \emph{convex} if $I(u,v)\subseteq S$ for all $u,v\in S$, and an induced subgraph $G[S]$ is convex if $S$ is convex. In particular, a cycle is \emph{convex} if it is a convex subgraph. A graph is a \emph{partial cube} if it is isomorphic to an isometric subgraph of a hypercube. We use the convention that $Q_0$ is the single-vertex graph. For $n\geq 1$, let $Q_n^{-}$ denote the graph obtained from $Q_n$ by deleting one vertex.

Every $k$-median graph is connected. To see this, let $\mu$ be a medico vertex. Then $|I(\mu,u,v)|=1$ for all $u,v\in V(G)$, which implies that $I(u,v)\neq\varnothing$. Hellmuth and Thekkumpadan Puthiyaveedu~\cite{HP2025} also proved that every $k$-median graph is bipartite.

We next recall the distance-static quartets and the quadrangle condition from~\cite{HP2025}. We also introduce two configurations of such quartets that will be used in the proof of Theorem~\ref{thm:problem1}.

\begin{definition}[\cite{HP2025}]\label{def:static-quartet}
Let $s\geq 1$ be an integer and $v\in V(G)$. A quartet $(x,z,y,v)\in V(G)^{4}$ is \emph{distance-$s$-static rooted at $v$}, if $d(x,v)=d(z,v)=s=d(y,v)-1$ and $d(x,z)=2$ with $y$ a common neighbor of $x$ and $z$.
\end{definition}

The quartet satisfies the \emph{quadrangle condition} if there exists a vertex $u$ such that $ux,uz\in E(G), d(v,u)=s-1.$ We call the quartet \emph{good} if the quadrangle condition holds, and \emph{bad} otherwise.

To distinguish certain configurations of distance-static
quartets with respect to a vertex adjacent to their root,
we introduce the following terminology.

\begin{definition}\label{def:quartet-types}
Let $(x,z,y,v)$ be a distance-$s$-static quartet and let $w$ be a neighbor of $v$. The quartet is called a \emph{mixed quartet of type $M_s$} associated with $w$ if, up to interchanging $x$ and $z$, $d(w,x)=s-1,~ d(w,z)=s+1,~ d(w,y)=s.$ It is called an \emph{inward quartet of type $D_s$} associated with $w$ if $d(w,x)=d(w,z)=s+1,~ d(w,y)=s.$
\end{definition}

Every distance-$1$-static quartet is good, since its root is a common neighbor of the two vertices at distance one from it. A graph $G$ is \emph{$v$-meshed} if every distance-$s$-static quartet rooted at $v$ is good for every $s\geq 1$. In a bipartite graph, meshedness is equivalent to $v$-meshedness for every $v\in V(G)$~\cite{HP2025}. Furthermore, Hellmuth and Thekkumpadan Puthiyaveedu~\cite{HP2025} showed that every $k$-median graph is $\mu$-meshed for each of its medico vertices $\mu$.

We record a standard distance property that will be used
repeatedly in the following proof.

\begin{lemma}[\cite{HP2025}]\label{lem:distance-facts}
Let $G$ be a connected graph. For every $uv\in E(G)$ and
$x\in V(G)$,
\[
0\leq |d_G(x,u)-d_G(x,v)|\leq 1.
\]
Moreover, $G$ is bipartite if and only if $d_G(x,u)\neq d_G(x,v)$ for every $uv\in E(G)$ and $x\in V(G)$.
\end{lemma}

The following two classical characterizations connect the
quadrangle condition with modularity and medianity.

\begin{proposition}[\cite{HP2025}]\label{prop:medico-root1}
A graph $G$ is modular if and only if it is connected, bipartite,
and meshed.
\end{proposition}

\begin{proposition}[\cite{HP2025,KlavzarMulder1999}]
\label{prop:medico-root2}
A graph $G$ is median if and only if it is modular and
$K_{2,3}$-free.
\end{proposition}

For the characterization of regular $k$-median graphs, we shall
use the following criterion for hypercubes, based on results of
Mulder~\cite{Mulder1979} and Hedman and Pong~\cite{HedmanPong2010}.

\begin{lemma}[\cite{HedmanPong2010, Mulder1979}]
\label{thm:hypercube-characterization}
Let $r\geq 2$ and let $G$ be a connected bipartite $r$-regular
graph. Then $G\cong Q_r$ if and only if $|V(G)|=2^r$ and every
pair of vertices at distance two has exactly two common neighbors.
\end{lemma}

\section{Modularity of $Q_3^{-}$-free $k$-median graphs}
\label{sec:problem1}

In this section, we prove that every $Q_{3}^{-}$-free $k$-median graph is modular. Our proof is based on the propagation of meshedness between adjacent vertices through an analysis of distance-static quartets.

Let $wv\in E(G)$, where $G$ is bipartite, and let $(x,z,y,v)$ be a distance-$s$-static quartet rooted at $v$. Set $\sigma(t):=d(w,t)-d(v,t)$ for $t\in V(G)$. By Lemma~\ref{lem:distance-facts}, $\sigma(t)\in\{-1,1\}$. For $t\in\{x,z\}$, the equality
\[
\begin{aligned}
d(w,y)-d(w,t)
&=d(v,y)-d(v,t)+\sigma(y)-\sigma(t)\\
&=1+\sigma(y)-\sigma(t).
\end{aligned}
\]
As $yt\in E(G)$, this difference must belong to $\{-1,1\}$. Hence, $\sigma(t)=-1$ and $\sigma(y)=1$ cannot occur simultaneously. Up to interchanging $x$ and $z$, there are therefore four possibilities:
\[
\begin{array}{c|ccc}
&\sigma(x)&\sigma(z)&\sigma(y)\\ \hline
\text{Case I}&-1&-1&-1\\
\text{Case II}&-1&1&-1\\
\text{Case III}&1&1&-1\\
\text{Case IV}&1&1&1
\end{array}
\]
Cases II and III are the mixed and inward quartets, respectively. We first deal with these two cases.

\begin{lemma}\label{lem:mixed}
Let $G$ be a connected, bipartite, and $Q_{3}^{-}$-free graph, and let $wv\in E(G)$. If $G$ is $w$-meshed, then every mixed quartet of type $M_s$ associated with $w$ is good for $s\ge1$.
\end{lemma}

\begin{proof}
The case $s=1$ is immediate. Suppose to the contrary that
$(x,z,y,v)$ is a bad mixed quartet with $s\geq2$ minimum. We may assume $d(w,x)=s-1$, $d(w,z)=s+1$, and $d(w,y)=s$.

Choose a neighbor $q$ of $z$ on a shortest $v,z$-path. Then
$d(v,q)=s-1$. By Lemma \ref{lem:distance-facts}, $d(w,q)\in \{s-2,s\}$, while $qz\in E(G)$ and $d(w,z)=s+1$ give $d(w,q)\in \{s,s+2\}$. Hence, $d(w,q)=s$. Since $q,y$ are distinct neighbors of $z$ with $d(w,q)=d(w,y)=s$, the quartet $(q,y,z,w)$ is distance-$s$-static rooted at $w$. By $w$-meshedness, there is a vertex $b$ with $bq,by\in E(G),~d(w,b)=s-1$. By Lemma~\ref{lem:distance-facts}, $d(v,b)\in\{s-2,s\}$, while $by\in E(G)$ and $d(v,y)=s+1$ imply $d(v,b)\in\{s,s+2\}$. Hence, $d(v,b)=s$.

If $b=x$, then $q$ is a common neighbor of $x$ and $z$ with $d(v,q)=s-1$, contradicting the badness of $(x,z,y,v)$. Thus, $b\neq x$. Since $d(w,x)=d(w,b)=s-1$ and $d(w,y)=s$, the quartet $(x,b,y,w)$ is distance-$(s-1)$-static rooted at $w$. By $w$-meshedness, there exists a vertex $c$ such that $cx,cb\in E(G), d(w,c)=s-2.$ Similarly, $d(v,c)=s-1$. Moreover, $c\neq q$ since $d(w,c)=s-2$ and $d(w,q)=s$. Therefore, $(c,q,b,v)$ is a distance-$(s-1)$-static quartet rooted at $v$. Since $d(w,c)=s-2$, $d(w,q)=s$, and $d(w,b)=s-1$, it is a mixed quartet of type $M_{s-1}$ associated with $w$. By the minimality of $s$, this quartet is good. Hence, there exists a vertex $p$ such that $pc,pq\in E(G), d(v,p)=s-2$.

The seven vertices $x,y,z,b,c,p,q$ are pairwise distinct. Moreover, $qx,cz\notin E(G)$, since either edge would contradict the badness of $(x,z,y,v)$. All other possible additional edges are excluded by bipartiteness and the distances from $v$. Thus, these seven vertices induce
a $Q_3^{-}$ in $G$, a contradiction.
\end{proof}

The mixed-quartet lemma also yields the inward case.

\begin{lemma}\label{lem:inward}
Let $G$ be a connected, bipartite, and $Q_{3}^{-}$-free graph, and let $wv\in E(G)$. If $G$ is $w$-meshed, then every inward quartet of type $D_s$ associated with $w$ is good for $s\ge 1$.
\end{lemma}

\begin{proof}
The case $s=1$ is immediate. Suppose to the contrary that bad inward quartets exist, and choose one $(x,z,y,v)$ with $s\geq 2$ minimal. Let $p$ be the neighbor of $x$ on a shortest $v,x$-path, so $d(v,p)=s-1$. By Lemma~\ref{lem:distance-facts}, $d(w,p)\in\{s-2,s\}$, while $px\in E(G)$ and $d(w,x)=s+1$ imply $d(w,p)\in\{s,s+2\}$. Hence, $d(w,p)=s$.

Since $p\neq y$ and both are adjacent to $x$, $(p,y,x,w)$ is a distance-$s$-static quartet rooted at $w$. By $w$-meshedness, there exists a vertex $a$ such that $ap,ay\in E(G), d(w,a)=s-1.$ It follows that $d(v,a)=s$. Moreover, $a\neq x,z$, since $d(w,x)=d(w,z)=s+1$. Thus, $(a,z,y,v)$ is a mixed quartet of type $M_s$ associated with $w$. By Lemma~\ref{lem:mixed}, there exists a vertex $t$ such that $ta,tz\in E(G), d(v,t)=s-1$. Since $tz\in E(G)$ and $d(w,z)=s+1$, we obtain $d(w,t)=s$. If $p=t$, then $p$ is a common neighbor of $x$ and $z$ with $d(v,p)=s-1$, contradicting the badness of $(x,z,y,v)$. Hence, $p\neq t$.

The quartet $(p,t,a,v)$ is a distance-$(s-1)$-static quartet rooted at $v$. Since $d(w,p)=d(w,t)=s$ and $d(w,a)=s-1$, it is an inward quartet of type $D_{s-1}$ associated with $w$. By the minimality of $s$, this quartet is good, so there exists a vertex $b$ such that $bp,bt\in E(G), d(v,b)=s-2$.

The seven vertices $b,p,t,x,a,z,y$ are pairwise distinct, and the nine edges $bp,bt,px,pa,ta,tz,\\xy,ay,zy$ are present. Moreover, $pz,tx\notin E(G)$, since either edge would contradict the badness of $(x,z,y,v)$. All other additional edges are excluded by bipartiteness and the distances from $v$. Thus, these seven vertices induce a $Q_{3}^{-}$ in $G$, a contradiction.
\end{proof}

We can now establish propagation across an edge.

\begin{proposition}\label{thm:root-propagation}
Let $G$ be a connected, bipartite, and $Q_{3}^{-}$-free graph. If $wv\in E(G)$ and $G$ is $w$-meshed, then $G$ is $v$-meshed.
\end{proposition}

\begin{proof}
Let $(x,z,y,v)$ be an arbitrary distance-$s$-static quartet rooted at $v$. The case $s=1$ is immediate, so assume $s\geq 2$. By the preceding classification, we consider the following four cases.

\noindent\emph{Case I.}
We have $d(w,x)=d(w,z)=s-1$ and $d(w,y)=s$. By $w$-meshedness, there exists a common neighbor $u$ of $x$ and $z$ with $d(w,u)=s-2$. Since $wv,ux\in E(G)$ and $d(v,x)=s$, we obtain
$d(v,u)=s-1$. Hence, the quartet is good.

\noindent\emph{Cases II and III.}
The quartet is mixed or inward, respectively, and hence is good by Lemmas~\ref{lem:mixed} and~\ref{lem:inward}.

\noindent\emph{Case IV.}
We have $d(w,x)=d(w,z)=s+1$ and $d(w,y)=s+2$. By $w$-meshedness, there exists a common neighbor $u$ of $x$ and $z$ with $d(w,u)=s$. Since $wv,ux\in E(G)$ and $d(v,x)=s$, we have $d(v,u)\in\{s-1,s+1\}$. If $d(v,u)=s-1$, the quartet is good. Otherwise, $d(v,u)=s+1$, and $(x,z,u,v)$ is an inward quartet of type $D_s$ associated with $w$. By Lemma~\ref{lem:inward}, there exists a common neighbor $q$ of $x$ and $z$ with $d(v,q)=s-1$. Thus, the original quartet is good.

In all cases, the quartet is good. Therefore, $G$ is $v$-meshed.
\end{proof}

Connectedness extends this local property to the whole graph.

\begin{proposition}\label{prop:all-roots}
Let $G$ be a connected, bipartite, and $Q_{3}^{-}$-free graph. If $G$ is $w$-meshed for some $w\in V(G)$, then $G$ is meshed and modular.
\end{proposition}

\begin{proof}
For any $x\in V(G)$, apply Proposition~\ref{thm:root-propagation} successively along a $w,x$-path. Thus, $G$ is $x$-meshed, and hence meshed because $x$ is arbitrary. By Proposition~\ref{prop:medico-root1}, $G$ is modular.
\end{proof}

\begin{proof}[\textbf{Proof of Theorem~\ref{thm:problem1}}]
Let $G$ be a $Q_{3}^{-}$-free $k$-median graph and let $\mu$ be a medico vertex. The graph $G$ is connected, bipartite, and $\mu$-meshed. Proposition~\ref{prop:all-roots} implies that $G$ is modular.

If a non-median $k$-median graph contains no induced $Q_{3}^{-}$, it is therefore modular. By Proposition~\ref{prop:medico-root2}, it must contain an induced $K_{2,3}$, as required.
\end{proof}

\section{Hypercube characterization of regular $k$-median graphs} \label{sec:regular-structure}

In this section, let $G$ be a finite $r$-regular
$\Ktwothree$-free $k$-median graph and let $\mu$ be a medico vertex of $G$. $G$ is bipartite and $\mu$-meshed. Since $G$ is connected, the cases $r=0$ and $r=1$ give $G\cong Q_0$ and $G\cong Q_1$, respectively. Henceforth assume $r\ge2$. For $i\ge0$, let $L_i:=\{v\in V(G):d(\mu,v)=i\}$ and set $L_{-1}:=\varnothing$. For $v\in L_i$, define
 \[
 N^-(v):=N(v)\cap L_{i-1}~\text{and}~
 N^+(v):=N(v)\cap L_{i+1},
 \]
 and write $d^-(v):=|N^-(v)|$ and $d^+(v):=|N^+(v)|$. Since $G$ is bipartite and $r$-regular, every edge joins consecutive  distance layers, and thus
 \begin{equation}\label{eq:degree-split}
 d^-(v)+d^+(v)=r,
 \end{equation}
 for $v\in V(G)$. Moreover, any two distinct vertices have at most two common neighbors; otherwise they would induce a $K_{2,3}$.

\begin{lemma}\label{lem:down-square}
 Let $i\ge1$ and let $x,z\in L_i$ be distinct neighbors of some $y\in L_{i+1}$. Then, $x$ and $z$ have a unique common neighbor $u\in L_{i-1}$. In particular, $\langle u,x,y,z,u\rangle$ is a square.
\end{lemma}

\begin{proof}
 The existence of $u$ follows from $\mu$-meshedness. If there were two such vertices $u,u'$, then $x$ and $z$ would have the three common neighbors $y,u,u'$, contradicting $K_{2,3}$-freeness.
\end{proof}

Relative to a medico vertex $\mu$, the distances along every induced square, in cyclic order, are $i-1,i,i+1,i$ for some $i\ge1$ (see~\cite{HP2025}). Thus each square has a unique vertex closest to $\mu$, called its \emph{bottom}, and a unique vertex farthest from $\mu$, called its \emph{top}. For $i\ge1$, an \emph{upper wedge at level $i$} is a pair $(y;\{x,z\})$ with $y\in L_{i+1}$ and distinct $x,z\in N^-(y)$. A \emph{lower wedge at level $i$} is a pair $(\{x,z\};u)$ with $u\in L_{i-1}$ and distinct $x,z\in N^+(u)$. Denote their sets by $\mathcal U_i$ and $\mathcal D_i$, respectively, and put
 \begin{equation}\label{eq:wedge-counts}
 \begin{aligned}
 U_i:=|\mathcal U_i|&=\sum_{y\in L_{i+1}}\binom{d^-(y)}{2},\\
 D_i:=|\mathcal D_i|&=\sum_{u\in L_{i-1}}\binom{d^+(u)}{2}.
 \end{aligned}
 \end{equation}

Lemma~\ref{lem:down-square} associates an upper wedge with a unique lower wedge. We now show that this correspondence is bijective.

\begin{lemma}\label{lem:wedge-balance}
 For every $i\ge1$, the map $\Phi_i:\mathcal U_i\to\mathcal D_i$ defined by $\Phi_i(y;\{x,z\})=(\{x,z\};u)$, where $u$ is the unique common neighbor of $x,z$ in $L_{i-1}$, is a bijection. Therefore, $U_i=D_i$.
\end{lemma}

\begin{proof}
 By Lemma~\ref{lem:down-square}, $\Phi_i$ is well-defined. If two upper wedges have the same image but different upper vertices $y,y'$, then $x,z$ have three common neighbors $u,y,y'$, a  contradiction. Hence, $\Phi_i$ is injective and $U_i\le D_i$.

 By~\eqref{eq:degree-split}, for every $v\in V(G)$,
 \begin{equation}\label{eq:wedge-local-balance}
 \binom{d^-(v)}{2}-\binom{d^+(v)}{2}
 =\frac{r-1}{2}\bigl(d^-(v)-d^+(v)\bigr).
 \end{equation}
 Each edge is counted once in $\sum_vd^-(v)$ and once in $\sum_vd^+(v)$. Summing~\eqref{eq:wedge-local-balance} therefore yields
 \begin{equation}\label{eq:global-balance}
 \sum_{v\in V(G)}\binom{d^-(v)}{2}
 =\sum_{v\in V(G)}\binom{d^+(v)}{2}.
 \end{equation}
 Since $d^-(v)\le1$ for $v\in L_0\cup L_1$, the two sides of \eqref{eq:global-balance} equal $\sum_{i\ge1}U_i$ and $\sum_{i\ge1}D_i$, respectively. Thus, $\sum_{i\ge1}(D_i-U_i)=0$. As every term is nonnegative, $U_i=D_i$ for each $i\ge1$. The injection $\Phi_i$ is therefore surjective, proving the claim.
\end{proof}

The bijection gives the reverse square completion, which does not follow directly from $\mu$-meshedness.

\begin{corollary}\label{lem:up-square}
 Let $i\ge1$ and let $x,z\in L_i$ be distinct neighbors of some
 $u\in L_{i-1}$. Then $x$ and $z$ have a unique common neighbor
 $y\in L_{i+1}$.
\end{corollary}

\begin{proof}
 The lower wedge $(\{x,z\};u)$ has a unique preimage under
 the bijection $\Phi_i$ of Lemma \ref{lem:wedge-balance}. Its upper vertex is the required $y$.
\end{proof}

We use these two square completions to determine the distance layers. A path $\langle v_0,v_1,\cdots,v_t\rangle$ is called \emph{monotone} if $v_j\in L_{h+j}$ for all $0\le j\le t$ and some $h\ge0$.

\begin{lemma}\label{lem:layer-propagation}
 Let $1\le i<r$. Suppose that for $0\le j\le i$, $|L_j|=\binom rj$ and every $v\in L_j$ satisfies $d^-(v)=j$ and $d^+(v)=r-j$. Then
 \begin{enumerate}
 \item[(i)] every $z\in L_{i+1}$ satisfies $d^-(z)=i+1$ and $d^+(z)=r-i-1$;
 \item[(ii)] $|L_{i+1}|=\binom r{i+1}$;
 \item[(iii)] every monotone path $\langle x,y,z\rangle$, with $x\in L_{i-1}$, $y\in L_i$, and $z\in L_{i+1}$, lies in a unique square $\langle x,y,z,y',x\rangle$ with $y'\in L_i\setminus\{y\}$.
 \end{enumerate}
\end{lemma}

\begin{proof}
Fix $z\in L_{i+1}$ and choose $y\in N^-(z)$ on a shortest $\mu,z$-path. For each $y'\in N^-(z)\setminus\{y\}$, Lemma~\ref{lem:down-square} gives a unique common neighbor $x\in L_{i-1}$ of $y$ and $y'$. Define the map $\phi_{z,y}:N^-(z)\setminus\{y\}
\longrightarrow N^-(y),$
\[
\phi_{z,y}(y'):=x.
\]
If two distinct vertices $y'_1,y'_2$ have the same image $x$, then $x$ and $z$ have three distinct common neighbors $y,y'_1,y'_2$, contrary to the $\Ktwothree$-freeness of $G$.
Thus $\phi_{z,y}$ is injective, and hence
\begin{equation}\label{eq:upper-bound-down-degree}
1\leq d^-(z)\leq d^-(y)+1=i+1.
\end{equation}

Let $e_i$ denote the number of edges between $L_i$ and $L_{i+1}$. Counting these edges from both layers yields
\begin{equation}\label{eq:edge-count-Li}
e_i=|L_i|(r-i)
=\binom{r}{i}(r-i)
=\sum_{z\in L_{i+1}}d^-(z).
\end{equation}
Since $i<r$, we have $e_i>0$, so $L_{i+1}\neq\varnothing$.

Let $\mathcal S_i$ be the set of squares with bottom in $L_{i-1}$, top in $L_{i+1}$, and the other two vertices in $L_i$. By Lemmas~\ref{lem:down-square} and \ref{lem:up-square}, counting these squares by their top and bottom vertices gives
\begin{equation}\label{eq:square-count}
\begin{aligned}
|\mathcal S_i|
&=\sum_{z\in L_{i+1}}\binom{d^-(z)}{2}
=\sum_{x\in L_{i-1}}\binom{d^+(x)}{2}
=|L_{i-1}|\binom{r-i+1}{2}\\
&=\binom{r}{i-1}\binom{r-i+1}{2}
=\frac{i}{2}\binom{r}{i}(r-i)
=\frac{i}{2}e_i.
\end{aligned}
\end{equation}

By~\eqref{eq:upper-bound-down-degree}, $d^-(z)-1\leq i$, and therefore $\binom{d^-(z)}{2}\leq\frac{i}{2}d^-(z)$ for every $z\in L_{i+1}$. On the other hand, by \eqref{eq:edge-count-Li} and \eqref{eq:square-count},
\[
\sum_{z\in L_{i+1}}
\left(
\frac{i}{2}d^-(z)
-\binom{d^-(z)}{2}
\right)
=\frac{i}{2}e_i-|\mathcal S_i|=0.
\]
Since every summand is nonnegative, each must be zero. Thus, $\binom{d^-(z)}{2}=\frac{i}{2}d^-(z)$ for every $z\in L_{i+1}$. As $d^-(z)\geq1$, it follows that $d^-(z)-1=i$, and hence $d^-(z)=i+1$. By~\eqref{eq:degree-split}, $d^+(z)=r-i-1$. This proves~(i).

Counting the edges between $L_i$ and $L_{i+1}$ from the latter layer now gives $e_i=(i+1)|L_{i+1}|$. Together with~\eqref{eq:edge-count-Li}, we obtain
\[
|L_{i+1}|
=\frac{\binom{r}{i}(r-i)}{i+1}
=\binom{r}{i+1},
\]
which proves~(ii).

For~(iii), recall that the map $\phi_{z,y}:N^-(z)\setminus\{y\}
\longrightarrow N^-(y)$ is injective. By~(i), $|N^{-}(z)\setminus\{y\}|=d^-(z)-1=i$, while $|N^-(y)|=d^-(y)=i$. Hence, $\phi_{z,y}$ is bijective.

Now let $\langle x,y,z\rangle$ be a monotone path with $x\in L_{i-1}$, $y\in L_i$, and $z\in L_{i+1}$. Since $x\in N^-(y)$, there exists a unique $y'\in N^-(z)\setminus\{y\}$ such that $\phi_{z,y}(y')=x$. Thus, $x$ is adjacent to $y'$, and $y'$ is adjacent to $z$. Therefore, $\langle x,y,z,y',x\rangle$ is a square.

To prove uniqueness, suppose that another vertex $y''$ also completes $\langle x,y,z\rangle$ to a square. Since $y''$ is adjacent to both $x\in L_{i-1}$ and $z\in L_{i+1}$, we have $d(\mu,y'')\in\{i-2,i\}$ and $d(\mu,y'')\in\{i,i+2\}$. Hence, $y''\in L_i$. It follows that $y''\in N^-(z)\setminus\{y\}$ and $\phi_{z,y}(y'')=x$. By the injectivity of $\phi_{z,y}$, we conclude that $y''=y'$. Therefore, the square is unique.
\end{proof}

\begin{proposition}\label{prop:layer-formulas}
 The nonempty distance layers are precisely $L_0,\ldots,L_r$, and for $0\le i\le r$,
 \begin{equation}\label{eq:layer-formulas}
 |L_i|=\binom ri,~
 d^-(v)=i,\text{and}~ d^+(v)=r-i~\text{for}~v\in L_i.
 \end{equation}
 Moreover, every monotone path of length two lies in a unique square.
\end{proposition}

\begin{proof}
 We have $L_0=\{\mu\}$ and $|L_1|=r$, with $d^-(v)=1$ for every $v\in L_1$. Starting with these two layers, Lemma~\ref{lem:layer-propagation} applies successively for $i=1,\ldots,r-1$ and proves~\eqref{eq:layer-formulas} together with the square-completion assertion. Since every vertex in $L_r$ has upper degree zero, no further layer exists.
\end{proof}

\begin{proof}[\textbf{Proof of Theorem~\ref{thm:hypercube-main}}]
Since $G$ is connected, the conclusion is immediate for $r\leq 1$. Assume $r\geq 2$. By Proposition~\ref{prop:layer-formulas},
\[
|V(G)|=\sum_{i=0}^{r}\binom{r}{i}=2^r.
\]

Let $x,z\in V(G)$ with $d(x,z)=2$, and let $y$ be a common neighbor of $x$ and $z$. Since every edge joins consecutive distance layers, $x$ and $z$ either lie in the same layer or in
layers whose indices differ by two.

If $x$ and $z$ lie in the same layer, then Lemmas~\ref{lem:down-square} and~\ref{lem:up-square} guarantee a second common neighbor distinct from $y$, according to whether $y$ lies in the next higher or lower layer. Otherwise, $\langle x,y,z\rangle$ or its reverse is a monotone path, and Proposition~\ref{prop:layer-formulas} yields a second common neighbor. Thus every pair of vertices at distance two has at least two common neighbors. Since $G$ is bipartite and $\Ktwothree$-free, no two distinct vertices can have three common neighbors. Hence, $|N(x)\cap N(z)|=2$ whenever $d(x,z)=2$.

Therefore, by Lemma~\ref{thm:hypercube-characterization}, we conclude that $G\cong Q_r$.
\end{proof}

\section{Concluding remarks}\label{sec:conclusion}

We have shown that every $Q_3^-$-free $k$-median graph is modular. Therefore, a $k$-median graph containing neither an induced $Q_3^-$ nor an induced $K_{2,3}$ is median, thereby resolving the problem posed by Hellmuth and Thekkumpadan Puthiyaveedu. We have also proved that every finite $r$-regular $K_{2,3}$-free $k$-median graph is isomorphic to $Q_r$.

The latter result extends Mulder's characterization of finite regular median graphs under the additional assumption of $K_{2,3}$-freeness. In the proof, this assumption ensures that any two distinct vertices have at most two common neighbors and thus guarantees the uniqueness of the square completions used in the layer-counting argument. It remains natural to ask whether regularity alone yields the same conclusion.

\begin{problem}\label{prob:regular-kmedian}
Is every finite $r$-regular $k$-median graph isomorphic to $Q_r$?
\end{problem}

A further question concerns whether the forbidden induced subgraphs in Theorem~\ref{thm:problem1} can be required to be convex. The distinction between induced and convex subgraphs is essential. For example, $Q_3$ contains an induced $Q_3^{-}$, but no convex $Q_3^{-}$, since every convex subgraph of a modular graph is modular, whereas $Q_3^{-}$ is not modular. This leads to the following question.

\begin{problem}
Does every non-median $K_{2,4}$-free $k$-median graph contain a convex $Q_3^{-}$ or a convex $K_{2,3}$?
\end{problem}

\end{document}